\documentclass[11pt,a4paper]{amsart}
\usepackage[T1]{fontenc}
\usepackage{lmodern}
\usepackage[hmargin=21mm,top=22mm,bottom=22mm]{geometry}
\usepackage{amsmath,amssymb,amsthm}
\usepackage[hidelinks]{hyperref}
\hypersetup{
  pdftitle={A Sharp Bound for Nilpotent Approximation in C*-Algebras},
  pdfauthor={Zakariae Aznay, Fadil Chabbabi, Hassan Zariouh},
  pdfsubject={Distance to nilpotent elements and the spectral radius},
  pdfkeywords={C*-algebra, nilpotent approximation, quasinilpotent element,
    spectral radius, Riesz operator, quasidiagonal operator}
}

\newtheorem{theorem}{Theorem}
\newtheorem{corollary}[theorem]{Corollary}
\theoremstyle{remark}
\newtheorem*{remark}{Remark}
\DeclareMathOperator{\Nil}{Nil}
\DeclareMathOperator{\dist}{dist}
\DeclareMathOperator{\BDN}{BDN}
\DeclareMathOperator{\PC}{PC}
\newcommand{\R}{\mathcal R}
\newcommand{\K}{\mathcal K}
\newcommand{\Q}{\mathcal Q}
\newcommand{\B}{\mathcal B}
\newcommand{\C}{\mathbb C}

\makeatletter
\renewcommand{\@settitle}{\begin{center}\LARGE\@title\end{center}}
\renewcommand{\@setauthors}{%
  \begingroup
  \centering
  \def\and{\qquad}%
  {\large\authors\par}%
  \small
  \def\author##1{}%
  \def\address##1##2{\par\smallskip ##2\par}%
  \def\email##1##2{\href{mailto:##2}{\texttt{##2}}\quad}%
  \addresses\unskip\par
  \endgroup
  \global\let\addresses\@empty
}
\makeatother

\title[Nilpotent approximation in $C^*$-algebras]
  {A Sharp Bound for Nilpotent Approximation in $C^*$-Algebras}
\author[Z. Aznay]{Zakariae Aznay$^{1}$}
\author[F. Chabbabi]{Fadil Chabbabi$^{1}$}
\address{$^{1}$Laboratory (A.F.N.L.A.), Department of Mathematics, Faculty of Sciences,\\
  Abdelmalek Essa\^adi University, Tetouan, Morocco}
\email{aznay.zakariae@gmail.com}
\email{f.chabbabi@uae.ac.ma}
\author[H. Zariouh]{Hassan Zariouh$^{2}$}
\address{$^{2}$Department of Mathematics (CRMEFO), Laboratory (L. CS2A),\\
  Faculty of Science, Mohammed I University, 60000 Oujda, Morocco}
\email{h.zariouh@yahoo.fr}

\begin{document}
\begin{abstract}
We prove that in every $C^*$-algebra the distance from an element to the set of nilpotent elements is at most its spectral radius.
This bound is sharp and answers a question of Apostol and Salinas~\cite[p.~334]{AS}.
In particular, every quasinilpotent element is a norm limit of nilpotents.
We also obtain corresponding estimates for power-compact operators and for the approximation of quasidiagonal operators by block-diagonal nilpotents.
\end{abstract}
\maketitle

Let $A$ be a complex $C^*$-algebra. We write $\sigma(a)$ and $r(a)$ for the spectrum and the spectral radius of $a\in A$, respectively.
If $A$ is nonunital, we compute spectra in its unitization. Put
\[
 \Nil(A)=\{a\in A:a^m=0\text{ for some integer }m\ge1\},
 \qquad \Q(A)=\{a\in A:r(a)=0\}.
\]
All closures and distances are taken in norm.

Let $\B(H)$ denote the algebra of bounded linear operators on a complex Hilbert space $H$.
When $H$ is separable and infinite-dimensional, Apostol and Salinas \cite[Theorem~3.5]{AS} proved that
\[
 \dist(T,\Nil(\B(H)))\le r(T)\qquad (T\in\B(H)).
\]
They asked which $C^*$-algebras satisfy this inequality \cite[Problem~2, p.~334]{AS}.

Marcoux \cite[Problem~1.1]{Marcoux} and Somerset \cite{MO} asked whether every quasinilpotent element of a $C^*$-algebra is a norm limit of nilpotents.
Skoufranis \cite[Proposition~3.1]{Skoufranis} established this for approximately finite-dimensional $C^*$-algebras.

A proof formalized in Lean \cite{Lean} gives an affirmative answer for unital $C^*$-algebras.
Its triangular construction uses continuous functions on dyadic spectral intervals.
For $b\ge I$, the estimate in \cite[lines~405--407]{Lean} gives
$\dist(a,\Nil(A))\le16\|bab^{-1}\|$.
Rescaling $b$ gives the same bound for every positive invertible $b$.
By the spectral radius formula of Murphy and West \cite[Proposition~4]{MW}, extending Rota's result \cite{Rota}, we obtain
\[
 \dist(a,\Nil(A))
 \le 16\inf_{b\ge I}\|bab^{-1}\|=16r(a).
\]

We retain the triangular construction of \cite{Lean} and use piecewise linear functions on successive intervals of length one.
For each $t>r(a)$, we factor the error as the product of a row of norm at most $1$ and a column of norm at most $t$.

\begin{theorem}\label{main}
For every $C^*$-algebra $A$, unital or nonunital, and every $a\in A$,
\[
 \dist(a,\Nil(A))\le r(a).
\]
The constant $1$ is optimal even in the nonunital case.
\end{theorem}

\begin{proof}
The result is immediate if $A=\{0\}$. If $A$ is nonunital, the canonical homomorphism $\widetilde A\to\C$ annihilates every nilpotent in the unitization $\widetilde A$.
Hence $\Nil(\widetilde A)=\Nil(A)$, and $r(a)$ is unchanged. We may therefore assume that $A$ has an identity $I$.

Fix $t>r(a)$. Following the construction in \cite[p.~273]{MW}, set
\[
 h=2\sum_{j=0}^{\infty}t^{-2j}(a^j)^*a^j.
\]
The spectral radius formula gives
\[
 \big\|t^{-2j}(a^j)^*a^j\big\|^{1/j}=t^{-2}\|a^j\|^{2/j}
 \longrightarrow r(a)^2/t^2<1.
\]
Thus the series converges in norm. Shifting the summation index gives
\begin{equation}\label{identity}
 h\ge2I,\qquad a^*ha=t^2(h-2I).
\end{equation}
Since $I\le h-I\le(\|h\|-1)I$, the inverse $D=(h-I)^{-1}$ satisfies
\[
  \frac{1}{\|h\|-1}I\le D\le I.
\]

Let $N=\lceil\|h\|\rceil$. For integers $0\le k\le N$ and $s\in\mathbb R$, let
\[
 f_k(s)=(s-k)_+-(s-k-1)_+
 =\begin{cases}
 0,&s\le k,\\
 s-k,&k<s<k+1,\\
 1,&s\ge k+1.
 \end{cases}
\]
Here $u_+=\max\{u,0\}$. The elements $p_k=f_k(h)$ are commuting positive contractions.
Since $\sigma(h)\subseteq[2,N]$,
\[
 p_0=p_1=I,\qquad p_N=0,\qquad p_kD=Dp_k.
\]
If $k>j$ and $f_k(s)\ne0$, then $s>k\ge j+1$, so $f_j(s)=1$. Thus $f_kf_j=f_k$ for $k>j$. The continuous functional calculus gives $p_kp_j=p_k$ for $k>j$.
For $s\in\sigma(h)$ the sum telescopes to
\[
 \sum_{k=0}^{N-1} f_k(s)=s_+-(s-N)_+=s.
\]
Using $p_0=I$, $p_N=0$ and $D=(h-I)^{-1}$, we obtain
\begin{equation}\label{sums}
 \sum_{k=0}^{N-1}p_k=h,\qquad
 \sum_{k=1}^{N}p_k=h-I,\qquad
 \sum_{k=1}^{N}p_kD=I.
\end{equation}
Set
\[
 n_k=(I-p_{k-1})a p_kD\quad(1\le k\le N),\qquad n=\sum_{k=1}^N n_k.
\]
For $1\le j\le k\le N$, we have $p_kp_{j-1}=p_k$. Hence
\[
 p_kD(I-p_{j-1})=0,\qquad n_kn_j=0.
\]
Since $p_0=p_1=I$ and $p_N=0$, we have $n_1=n_N=0$.
A nonzero term $n_{i_1}\cdots n_{i_\ell}$ in $n^\ell$ must satisfy $2\le i_1<\cdots<i_\ell\le N-1$. Thus $n^{N-1}=0$.

To estimate the error, put
\[
 x_k=p_{k-1}h^{-1/2},\qquad y_k=h^{1/2}ap_kD\qquad (1\le k\le N).
\]
By \eqref{sums},
\[
 a-n=\sum_{k=1}^N(ap_kD-n_k)
 =\sum_{k=1}^N p_{k-1}ap_kD
 =\sum_{k=1}^N x_ky_k.
\]
Since $p_k^2\le p_k$ and $p_k$ commutes with $h$, we have
\[
 \sum_{k=1}^N x_kx_k^*=\sum_{k=1}^N p_{k-1}h^{-1}p_{k-1}
 =h^{-1}\sum_{k=0}^{N-1}p_k^2\le h^{-1}h=I.
\]
Also, by \eqref{identity},
\[
 y_k^*y_k=Dp_k(a^*ha)p_kD=t^2(h-2I)D^2p_k^2.
\]
Since $(h-2I)D^2$ is positive and commutes with each $p_k$, \eqref{sums} gives
\[
 \begin{aligned}
 \sum_{k=1}^N y_k^*y_k
 &=t^2(h-2I)D^2\sum_{k=1}^N p_k^2\\
 &\le t^2(h-2I)D^2(h-I)=t^2(I-D)\le t^2I.
 \end{aligned}
\]
Applying the Cauchy--Schwarz inequality \cite[Lemma~1.1, (1.2), p.~90]{MF} to $(x_k)$ and $(y_k^*)$, we obtain
\[
 \|a-n\|^2=\left\|\sum_{k=1}^N x_ky_k\right\|^2
 \le \left\|\sum_{k=1}^N x_kx_k^*\right\|
      \left\|\sum_{k=1}^N y_k^*y_k\right\|\le t^2\|I-D\|\le t^2.
\]
Since $t>r(a)$ was arbitrary, $\dist(a,\Nil(A))\le r(a)$.

For sharpness, take $a=1$ in $\C$ or $a(s)=s$ in the nonunital algebra $C_0((0,1])$. In both cases the only nilpotent is zero, so $\dist(a,\Nil(A))=\|a\|=r(a)=1$.
\end{proof}

\begin{remark}
Since $D\ge (\|h\|-1)^{-1}I$, the nilpotent $n$ constructed in the proof satisfies
\[
 \|a-n\|\le t\sqrt{\frac{\|h\|-2}{\|h\|-1}}<t,
 \qquad n^{\lceil\|h\|\rceil-1}=0.
\]
\end{remark}

Let $J$ be a closed two-sided ideal of $A$, and let $\pi:A\to A/J$ be the quotient map. Put
\[
 \Nil_J(A)=\{a\in A:a^m\in J\text{ for some integer }m\ge1\},\qquad
 \R_J(A)=\{a\in A:r(\pi(a))=0\}.
\]
We call the elements of $\R_J(A)$ \emph{Riesz elements relative to $J$}.

\begin{corollary}\label{ideal}
We have $\Nil_J(A)=\Nil(A)+J$ and $\overline{\Nil_J(A)}=\overline{\R_J(A)}$.
For every $a\in A$,
\[
 \dist(a,\R_J(A))=\dist(a,\Nil_J(A))=\dist(\pi(a),\Nil(A/J))\le r(\pi(a)).
\]
\end{corollary}

\begin{proof}
By the lifting theorem of Olsen and Pedersen \cite{OP}, every nilpotent in $A/J$ has a nilpotent lift in $A$.
Shulman \cite{Shulman} showed that the lift can be chosen with the same norm.
Thus
\[
 \Nil_J(A)=\pi^{-1}(\Nil(A/J))=\pi^{-1}(\pi(\Nil(A)))=\Nil(A)+J.
\]
The quotient norm and Theorem~\ref{main} applied in $A/J$ give
\begin{align*}
 \dist(a,\Nil_J(A))
 &=\inf_{n\in\Nil(A)}\inf_{j\in J}\|a-n-j\|\\
 &=\inf_{n\in\Nil(A)}\|\pi(a)-\pi(n)\|\\
 &=\dist(\pi(a),\Nil(A/J))\le r(\pi(a)).
\end{align*}
For $a\in\R_J(A)$ the right-hand side vanishes. Hence
\[
 \Nil_J(A)\subseteq\R_J(A)\subseteq\overline{\Nil_J(A)}.
\]
The two sets therefore have the same closure and the same distance from each $a\in A$.
\end{proof}

Taking $J=\{0\}$ gives $\overline{\Nil(A)}=\overline{\Q(A)}$.
For von Neumann algebras this answers a question of Skoufranis \cite[Question~4.4.11, p.~141]{Thesis}.

Let $H$ be any complex Hilbert space, and let $\K(H)$ be the ideal of compact operators on $H$.
For $T\in\B(H)$, write $r_e(T)=r(\pi(T))$ for the essential spectral radius, where $\pi:\B(H)\to\B(H)/\K(H)$.
Denote by $\R(H)$ the Riesz operators and by $\PC(H)$ the power-compact operators. Thus
\[
 \R(H)=\{T\in\B(H):r_e(T)=0\},\qquad
 \PC(H)=\{T\in\B(H):T^m\in\K(H)\text{ for some }m\ge1\}.
\]
Applying Corollary~\ref{ideal} with $A=\B(H)$ and $J=\K(H)$, we obtain
\[
 \PC(H)=\Nil(\B(H))+\K(H),\qquad \overline{\PC(H)}=\overline{\R(H)}
\]
and, for every $T\in\B(H)$,
\[
 \dist(T,\R(H))=\dist(T,\PC(H))\le r_e(T).
\]
In particular, every Riesz operator is a norm limit of power-compact operators.

For separable infinite-dimensional $H$, Apostol and Salinas \cite[Remark~4.2]{AS} observed the corresponding estimate in the Calkin algebra.
Salinas \cite[Theorem~2.3(b)]{Salinas} obtained a finer estimate for the distance to compact perturbations of nilpotents.

For the remainder of the paper, let $H$ be separable.
An operator $T\in\B(H)$ is \emph{quasidiagonal} if there is an increasing sequence of finite-rank orthogonal projections $(P_j)$ such that
\[
 P_j\longrightarrow I\quad\text{strongly}
 \qquad\text{and}\qquad \|TP_j-P_jT\|\longrightarrow0.
\]
An operator is \emph{block-diagonal} if it is an orthogonal direct sum of finite-dimensional operators.
For these notions, see Halmos \cite[pp.~902--903]{Halmos}.
We write $\BDN(H)$ for the set of block-diagonal operators that are nilpotent.

Davidson \cite[p.~467]{Davidson} asked whether every quasidiagonal quasinilpotent operator is a norm limit of quasidiagonal nilpotents.
Marcoux \cite[pp.~129--130]{Notes} asked whether the approximating nilpotents can be chosen block-diagonal.
Since every block-diagonal operator is quasidiagonal, Corollary~\ref{blocks} answers both questions.

\begin{corollary}\label{blocks}
If $T\in\B(H)$ is quasidiagonal, then $\dist(T,\BDN(H))\le r(T)$.
In particular, every quasidiagonal quasinilpotent operator is a norm limit of block-diagonal nilpotents.
\end{corollary}

\begin{proof}
Let $\varepsilon>0$. By Halmos's construction \cite[p.~903]{Halmos}, there is a block-diagonal operator $B=B_\varepsilon$ such that $\|T-B\|<\varepsilon$.

Let $H=\bigoplus_j H_j$ be the corresponding orthogonal decomposition into finite-dimensional subspaces.
For each $j$, let $E_j$ be the orthogonal projection onto $H_j$. Set
\[
 A=\{S\in\B(H):SE_j=E_jS\text{ for all }j\}.
\]
The commutant $A$ is a unital $C^*$-algebra containing $B$.
Each $S\in A$ is block-diagonal with respect to this decomposition.
If $S^q=0$, then $(S|_{H_j})^q=0$ for every $j$, with the same exponent $q$ for all blocks.
Thus $\Nil(A)\subseteq\BDN(H)$.

The norms of the powers of $B$ in $A$ and $\B(H)$ agree, so $r_A(B)=r(B)$.
By Theorem~\ref{main}, for every integer $m\ge1$,
\begin{align*}
 \dist(T,\BDN(H))
 &\le\|T-B\|+\dist(B,\Nil(A))\\
 &\le\varepsilon+r(B)\le\varepsilon+\|B^m\|^{1/m}.
\end{align*}
For fixed $m$, we have $B_\varepsilon^m\to T^m$ in norm as $\varepsilon\downarrow0$.
Hence
\[
 \dist(T,\BDN(H))\le\|T^m\|^{1/m}.
\]
Taking the infimum over $m$ gives the result by the spectral radius formula.
\end{proof}

\medskip
\noindent\textbf{Acknowledgements.}
The authors acknowledge the assistance of ChatGPT in interpreting the Lean code in \cite{Lean} and in the editorial revision of the manuscript.


\begin{thebibliography}{99}

\bibitem{AS} C. G. Apostol and N. Salinas, \href{https://msp.org/pjm/1975/61-2/pjm-v61-n2-p03-s.pdf\#page=9}{Nilpotent approximations and quasinilpotent operators}, \emph{Pacific J. Math.} \textbf{61} (1975), 327--337.

\bibitem{Davidson} K. R. Davidson, \href{https://www.math.uh.edu/~hjm/v017n4/0453DAVIDSON.pdf}{Domingo Herrero: His theorems and problems}, \emph{Houston J. Math.} \textbf{17} (1991), 453--476.

\bibitem{Halmos} P. R. Halmos, \href{https://doi.org/10.1090/S0002-9904-1970-12502-2}{Ten problems in Hilbert space}, \emph{Bull. Amer. Math. Soc.} \textbf{76} (1970), 887--933.

\bibitem{Lean} \texttt{@julianibarz} (Codex, GPT-6.2-sol), \href{https://lefttosolve.com/p/mo-420506}{Lean proof of the formal statement of MathOverflow question 420506}, Left to Solve, \href{https://github.com/lefttosolve2/open-math-agents/pull/179526}{pull request 179526}, merged 5 December 2026, \href{https://github.com/lefttosolve2/open-math-agents/pull/179526/files}{\texttt{proofs/mo-420506.lean}}.

\bibitem{Notes} L. W. Marcoux, \href{https://www.math.uwaterloo.ca/~lwmarcou/notes/pmath810.pdf}{\emph{An introduction to Banach algebras and operator algebras}}, lecture notes, University of Waterloo, 2021.

\bibitem{Marcoux} L. W. Marcoux, \href{https://doi.org/10.1007/s11785-022-01296-7}{Five Hilbert space problems in operator algebras}, \emph{Complex Anal. Oper. Theory} \textbf{16} (2022), Article 116.

\bibitem{MF} A. S. Mi\v{s}\v{c}enko and A. T. Fomenko, \href{https://www.mathnet.ru/eng/im1733}{The index of elliptic operators over $C^*$-algebras}, \emph{Math. USSR-Izv.} \textbf{15} (1980), 87--112.

\bibitem{MW} G. J. Murphy and T. T. West, \href{https://doi.org/10.1017/S0013091500016448}{Spectral radius formulae}, \emph{Proc. Edinburgh Math. Soc.} (2) \textbf{22} (1979), 271--275.

\bibitem{OP} C. L. Olsen and G. K. Pedersen, \href{https://doi.org/10.7146/math.scand.a-12248}{Corona $C^*$-algebras and their applications to lifting problems}, \emph{Math. Scand.} \textbf{64} (1989), 63--86.

\bibitem{Rota} G.-C. Rota, \href{https://doi.org/10.1002/cpa.3160130309}{On models for linear operators}, \emph{Comm. Pure Appl. Math.} \textbf{13} (1960), 469--472.

\bibitem{Salinas} N. Salinas, \href{https://jot.theta.ro/jot/archive/1980-003-002/1980-003-002-004.pdf}{On the distance to the set of compact perturbations of nilpotent operators}, \emph{J. Operator Theory} \textbf{3} (1980), 179--194.

\bibitem{Shulman} T. Shulman, \href{https://doi.org/10.1112/blms/bdn084}{Lifting of nilpotent contractions}, \emph{Bull. Lond. Math. Soc.} \textbf{40} (2008), 1002--1006.

\bibitem{Skoufranis} P. Skoufranis, \href{https://doi.org/10.7900/jot.2012nov15.1983}{Normal limits of nilpotent operators in $C^*$-algebras}, \emph{J. Operator Theory} \textbf{72} (2014), 135--158.

\bibitem{Thesis} P. D. Skoufranis, \href{https://escholarship.org/uc/item/9wv6f1z6}{\emph{Approximations in operator theory and free probability}}, Ph.D. thesis, UCLA, 2014.

\bibitem{MO} D. Somerset, \href{https://mathoverflow.net/questions/420506}{Is every quasi-nilpotent element in a $C^*$-algebra a norm-limit of nilpotent elements?}, MathOverflow, question 420506, 16 April 2022.

\end{thebibliography}
\end{document}